\documentclass[11pt, a4paper]{amsart}
\usepackage[a4paper, margin=2.5cm]{geometry}
\usepackage[utf8]{inputenc}
\usepackage[T1]{fontenc}
\usepackage[english]{babel}
\usepackage{amssymb}
\usepackage{booktabs}
\usepackage{hyperref}

\numberwithin{equation}{section}
\newtheorem{theorem}{Theorem}[section]
\newtheorem{proposition}[theorem]{Proposition}

\newtheorem{corollary}[theorem]{Corollary}
\theoremstyle{definition}
\newtheorem{definition}[theorem]{Definition}
\newtheorem{remark}[theorem]{Remark}
\newtheorem{example}[theorem]{Example}
\newtheorem{conjecture}[theorem]{Conjecture}

\title{On a numerical criterion for balanced threefolds}
\author{Luca Barbieri-Viale}
\address{Dipartimento di Matematica ``F. Enriques'', Universit\`a degli Studi di Milano\\ Via C. Saldini, 50\\ I-20133 Milano\\ Italy}
\urladdr{https://sites.unimi.it/barbieri/}
\email{luca.barbieri-viale@unimi.it}
\thanks{\textit{Special thanks.} The author gratefully acknowledges the invaluable assistance of Gemini Pro, especially in explaining and analyzing OpenAI's proof of Bloch's conjecture.}

\begin{document}

\begin{abstract}
We study the following numerical criterion generalizing Bloch's conjecture: for any smooth connected projective complex variety $X$ and any integer $0 \le w < \dim X$,
\[
X \text{ is balanced of weight } \le w \iff H^0(X, \Omega_X^q) = 0 \quad \text{for all } q > w.
\] Using the recent Quot-scheme virtual-localization proof of Bloch's conjecture for surfaces with $p_g = 0$, we discuss the obstructions in dimension three and prove the criterion in full for smooth projective complex threefolds admitting a good pencil or good fibration of surfaces, as well as for all uniruled threefolds ($\kappa(X) = -\infty$) and for all threefolds admitting a smooth minimal model of Kodaira dimension zero.
\end{abstract}

\maketitle

\vspace{0.6cm}
 
\section*{Introduction}

In~\cite{BV96}, we introduced the notion of a \emph{balanced variety} as a birational and motivic framework for the decomposition of the diagonal of Bloch~\cite{Blo80} and Bloch--Srinivas~\cite{BS83}. A central question, raised in~\cite[Remark~2]{BV96} and formulated as a conjecture below, is whether for a smooth connected projective complex manifold $X$ and any $0 \le w < \dim X$, balancing of weight $\le w$ is governed purely by the vanishing of holomorphic forms, namely $H^0(X, \Omega_X^q) = 0$ for all $q > w$. For surfaces, this numerical criterion is equivalent to Bloch's conjecture, which has recently been addressed in full generality via virtual localization on determinant-fixed Quot schemes~\cite{OAI26}.
The purpose of this note is to examine how far this surface result can be pushed into dimension three. 

In Section~1, we recall the geometry of balanced varieties (including the birational invariance of weight for smooth projective varieties), record the settlement of the surface case, and explain why the threefold criterion is inextricably tied to the Generalized Hodge Conjecture for $H^3(X, \mathbb{Q})$. 

In Section~2, we analyze the obstructions to applying the surface method to a general pencil or fibration of surfaces $S_t \subset X$ when $p_g(S_t) \ge 1$. 

In Section~3, we prove the numerical criterion for threefolds admitting a \emph{good pencil} or \emph{good fibration}---one whose general fiber satisfies $p_g(S_t) = 0$---by spreading out the surface Chow relation into a relative balancing and applying a relative Albanese reduction. As a direct consequence via the three-dimensional Minimal Model Program, we settle the numerical criterion completely for all uniruled threefolds ($\kappa(X) = -\infty$). We further establish the criterion for every threefold admitting a smooth minimal model of Kodaira dimension~$0$ via the Beauville--Bogomolov decomposition and torsion translations on the Albanese factor, and we conclude Section~3 by summarizing the structural limitations of virtual localization and the remaining open frontier for $\kappa(X) \ge 0$.

Finally, in the Appendix, we provide an \emph{errata corrige} to~\cite{BV96}, correcting the proof of~\cite[Proposition~1.2]{BV96}, exhibiting a counterexample showing that the weight of a balancing is not preserved under passing to Zariski open subsets, and proving the birational invariance of weight for smooth projective varieties in full generality.

\vfill

\clearpage 

\section{Balanced Varieties, Bloch's Conjecture, and Hodge Theory}

\subsection{Basic Geometry of Balanced Varieties}

Following~\cite{BV96}, we recall the motivic notion of a balanced variety, justified by the decomposition of the diagonal of Bloch~\cite{Blo80} and Bloch--Srinivas~\cite{BS83}. 
\begin{definition}[Balanced variety and weight]
Let $X$ be an equidimensional reduced separated scheme of finite type of dimension $n$ over a field $k$. We say that $X$ is \emph{balanced} if there exist:
\begin{enumerate}
    \item proper closed subschemes $Z_1, Z_2 \subset X$ nowhere dense in $X$,
    \item $n$-dimensional algebraic cycles $\Gamma_1, \Gamma_2$ on $X \times_k X$ supported on $Z_1 \times_k X$ and $X \times_k Z_2$ respectively, and
    \item a positive integer $N$,
\end{enumerate}
such that the following relation holds in the Chow group $\mathrm{CH}_n(X \times_k X)$:
\begin{equation}\label{eq:balancing}
N \Delta_X = \Gamma_1 + \Gamma_2.
\end{equation}
(Here and throughout, we omit brackets for the class of the diagonal $\Delta_X \in \mathrm{CH}_n(X \times_k X)$.) 
The subschemes $Z_1, Z_2$ are called the \emph{balance pans}, and the \emph{weight} of the balancing  
$$ \min\{\dim Z_1, \dim Z_2\} \in \{-\infty\} \cup \{0, 1, \dots, n-1\}$$ is non-negative whenever $X$ is proper of dimension $n \ge 1$. We say that $X$ is balanced of weight $\le w$ if it admits a balancing with $\min\{\dim Z_1, \dim Z_2\} \le w$, and \emph{universally balanced} of weight $\le w$ if $X_\Omega$ is balanced of weight $\le w$ over a universal domain $\Omega \supset k$.
\end{definition}

The basic functoriality properties established in~\cite[Section~1]{BV96} (as refined in the Appendix) show that balancing is a robust birational invariant:
\begin{itemize}
    \item \textit{Open subsets and birational invariance} (\cite[Proposition~1.2, Corollary~1.4]{BV96}): If $U \subset X$ is a dense Zariski open subset, then $X$ is balanced if and only if $U$ is balanced (without preserving weight in general; see Example~\ref{ex:open-counterexample}). In particular, being balanced is a birational invariant.
    \item \textit{Proper surjective morphisms} (\cite[Proposition~1.3]{BV96}): If $f : X' \to X$ is a proper surjective morphism of irreducible varieties of the same dimension and $X'$ is balanced of weight $\le w$, then $X$ is balanced of weight $\le w$ (since $\dim f(Z_i) \le \dim Z_i$).
    \item \textit{Birational invariance of weight for smooth projective varieties} (Theorem~\ref{thm:birat-weight}): Over any field $k$, weight $\le w$ is preserved under proper birational morphisms between irreducible smooth projective varieties. Over a field of characteristic~$0$---or, more generally, over any perfect field $k$ in every dimension where resolution of singularities holds (in particular, in dimension $\le 3$), as characteristic~$0$ is used solely to resolve indeterminacy---weight $\le w$ is preserved under dominant rational maps between irreducible smooth projective varieties of the same dimension and is a birational invariant.
    \item \textit{Products} (\cite[Proposition~1.5]{BV96}): If $X$ is balanced, then $X \times_k Y$ is balanced for any variety $Y$ over $k$.
\end{itemize}

For families, we introduced the relative notion (\cite[Definition~1.8, Proposition~1.9]{BV96}): a flat morphism $p : X \to S$ of relative dimension $n$ over an irreducible base $S$ of dimension $i$ is \emph{balanced} if $N \Delta_{X/S} = \Gamma_1 + \Gamma_2$ in $\mathrm{CH}_{n+i}(X \times_S X)$ for some positive integer $N$ and cycles $\Gamma_1, \Gamma_2$ supported on $Z_1 \times_S X$ and $X \times_S Z_2$, where $Z_1, Z_2 \subset X$ are proper closed subschemes flat over $S$. Relative balancing is stable under flat base change, composition with flat morphisms, and fiber products; in particular, if $p : X \to S$ is balanced, then the total space $X$ is balanced over $k$, and the generic fiber $X_{\eta}$ is balanced over $k(S)$.

\subsection{The Numerical Criterion and Bloch's Conjecture for Surfaces}

The action of a balancing~\eqref{eq:balancing} on cohomology and Chow groups yields immediate vanishings.
For a smooth projective complex variety $X$ balanced of weight $\le w$, \cite[Proposition~2.4]{BV96} proves that
\begin{equation}\label{eq:nec}
H^0(X, \Omega_X^q) = 0 \quad \text{for all } q > w.
\end{equation}
Remark~2 of~\cite{BV96} proposes that this necessary condition is also sufficient:

\begin{conjecture}[Numerical criterion for balanced varieties]\label{conj:num}
Let $X$ be a smooth connected projective complex manifold and let $0 \le w < \dim X$. Then
\[
X \text{ is balanced of weight } \le w \iff H^0(X, \Omega_X^q) = 0 \quad \text{for all } q > w.
\]
\end{conjecture}

For smooth projective complex surfaces ($\dim X = 2$), Conjecture~\ref{conj:num} is equivalent to Bloch's conjecture:
\begin{itemize}
    \item \textit{Weight $0$ ($p_g(X) = q(X) = 0$):} In~\cite{OAI26}, Bloch's conjecture for smooth connected projective complex surfaces with $p_g = q = 0$ is proved via virtual localization on determinant-fixed Quot schemes of $L_1 \oplus L_2$. After passing to a minimal model $X_0$ of general type (or a blowup $X$ of $X_0$ at up to three points when $K_{X_0}^2 \le 8$), \cite[Theorem~5.4, Propositions~6.1 and~7.1]{OAI26} produce a rational Chow relation
    \begin{equation}\label{eq:surface-rel}
    0 = c\Delta_X + \Gamma \quad \text{in } \mathrm{CH}^2(X \times X)_{\mathbb{Q}},
    \end{equation}
    where $c > 0$ and $\Gamma \in \sum_{a+b=2} \mathrm{CH}^a(X)_{\mathbb{Q}} \otimes \mathrm{CH}^b(X)_{\mathbb{Q}}$ is a finite sum of external products of algebraic cycles. Clearing denominators and any torsion in $\mathrm{CH}_2(X \times X)$ yields an integral balancing $N\Delta_X = \Gamma_1 + \Gamma_2$ where $\Gamma_1$ collects the $(2,0)$-terms (supported on $Z_1 \times X$ with $\dim Z_1 = 0$) and $\Gamma_2$ collects the $(1,1)$- and $(0,2)$-terms (supported on $X \times Z_2$ with $\dim Z_2 \le 1$). Thus $X$---and by Theorem~\ref{thm:birat-weight}, every smooth projective surface $S$ birational to $X$---is balanced of weight $0$. For $\kappa(S) < 2$ with $p_g = q = 0$, Bloch--Kas--Lieberman~\cite{BKL76} gives $\mathrm{CH}_0(S_\Omega)^0 = 0$, yielding weight $0$ as well.
    \item \textit{Weight $1$ ($p_g(X) = 0$, $q(X) > 0$):} Any minimal surface of general type with $p_g = 0$ has $q = 0$, so a surface with $p_g = 0$ and $q > 0$ necessarily has $\kappa(X) < 2$. By~\cite{BKL76}, $\mathrm{CH}_0(X_\Omega)^0$ is representable, so~\cite[Propositions~2.6 and~2.7]{BV96} imply that $X$ is balanced of weight $\le 1$, while~\eqref{eq:nec} excludes weight $0$.
    \item \textit{Unbalanced ($p_g(X) > 0$):} Excluded from weight $\le 1$ by~\eqref{eq:nec} (Mumford's theorem).
\end{itemize}
Thus, by the virtual-localization proof in~\cite{OAI26}, Conjecture~\ref{conj:num} holds completely for smooth projective complex surfaces.

\subsection{Relation to the Generalized Hodge and Nilpotence Conjectures}

To make the connection with Hodge theory precise, recall Grothendieck's \emph{Generalized Hodge Conjecture}~\cite{Gro69}. Let $X$ be a smooth projective complex manifold of dimension $n$. For integers $i, c \ge 0$, the \emph{coniveau filtration} on $H^i(X, \mathbb{Q})$ is defined by
\[
N^c H^i(X, \mathbb{Q}) := \sum_{\substack{Z \subset X \text{ closed} \\ \mathrm{codim}_X(Z) \ge c}} \ker\bigl(H^i(X, \mathbb{Q}) \to H^i(X \setminus Z, \mathbb{Q})\bigr),
\]
which by resolution of singularities and Deligne's mixed Hodge theory coincides with the sum of Gysin images
\[
N^c H^i(X, \mathbb{Q}) = \sum_{f : \widetilde{Z} \to X} \mathrm{im}\bigl(f_* : H^{i - 2c}(\widetilde{Z}, \mathbb{Q})(-c) \to H^i(X, \mathbb{Q})\bigr)
\]
as $f : \widetilde{Z} \to X$ ranges over morphisms from smooth projective varieties of dimension $n - c$ whose image has codimension $\ge c$ in $X$. Every class in $N^c H^i(X, \mathbb{Q})$ lies in the \emph{Hodge coniveau filtration}
\[
F_h^c H^i(X, \mathbb{Q}) := \text{the largest $\mathbb{Q}$-sub-Hodge structure of $H^i(X, \mathbb{Q})$ contained in } F^c H^i(X, \mathbb{C}),
\]
where $F^c H^i(X, \mathbb{C}) = \bigoplus_{p \ge c} H^{p, i-p}(X)$.

\begin{conjecture}[Generalized Hodge Conjecture $\mathrm{GHC}(X, i, c)$~\cite{Gro69}]\label{conj:ghc}
For every smooth projective complex manifold $X$ and all integers $i, c \ge 0$,
\[
N^c H^i(X, \mathbb{Q}) = F_h^c H^i(X, \mathbb{Q}).
\]
\end{conjecture}

For $c = 1$ on the entire cohomology group $H^i(X, \mathbb{Q})$, Hodge symmetry gives the equivalence $H^i(X, \mathbb{Q}) = F_h^1 H^i(X, \mathbb{Q}) \iff H^0(X, \Omega_X^i) = 0$. If $X$ is balanced of weight $\le w$ over $\mathbb{C}$, then base change to any universal domain $\Omega \supset \mathbb{C}$ shows that $X$ is universally balanced of weight $\le w$; by~\cite[Corollary~2.8]{BV96}, $H^i(X, \mathbb{Q}) = N^1 H^i(X, \mathbb{Q})$ for every $i > w$. Thus Conjecture~\ref{conj:num} directly implies the total coniveau-$1$ slice $\mathrm{GHC}(X, i, 1)$ for all $i > w$ whenever $H^0(X, \Omega_X^q) = 0$ for all $q > w$. In dimension three, Conjecture~\ref{conj:num} predicts that:
\begin{itemize}
    \item $H^{1,0} = H^{2,0} = H^{3,0} = 0 \iff X$ is balanced of weight $0$;
    \item $H^{2,0} = H^{3,0} = 0$ and $H^{1,0} \ne 0 \iff X$ is balanced of weight $1$;
    \item $H^{3,0} = 0$ and $H^{2,0} \ne 0 \iff X$ is balanced of weight $2$.
\end{itemize}
In all three cases $w \in \{0, 1, 2\}$, Conjecture~\ref{conj:num} implies $\mathrm{GHC}(X, 3, 1)$:
\[
H^0(X, \Omega_X^3) = 0 \implies H^3(X, \mathbb{Q}) = N^1 H^3(X, \mathbb{Q}),
\]
meaning there exists a proper divisor $Z_2 \subset X$ such that the restriction map $H^3(X, \mathbb{Q}) \to H^3(X \setminus Z_2, \mathbb{Q})$ vanishes.

Conversely, neither Conjecture~\ref{conj:num} nor Conjecture~\ref{conj:ghc} directly implies the other in full generality: Conjecture~\ref{conj:num} says nothing about proper sub-Hodge structures or higher coniveau $c \ge 2$, while Conjecture~\ref{conj:ghc} is purely cohomological (for surfaces with $p_g = 0$, $\mathrm{GHC}$ holds unconditionally, whereas Conjecture~\ref{conj:num} is Bloch's conjecture). Adding the Nilpotence Conjecture for correspondences---a direct consequence of Voevodsky's smash-nilpotence conjecture~\cite{Voe95}---however, closes the implication completely:

\begin{conjecture}[Nilpotence Conjecture~\cite{Voe95}]\label{conj:nilp}
Let $X$ be a smooth projective variety of dimension $n$ over a field $k$. Every numerically trivial (in particular, every homologically trivial, with respect to a Weil cohomology theory) correspondence in $\mathrm{CH}^n(X \times_k X)_{\mathbb{Q}}$ is nilpotent under composition of correspondences.
\end{conjecture}

In the following, we shall write $[\Gamma] \in H^{2n}(X \times X, \mathbb{Q})$ for the cycle class of a correspondence $\Gamma$.

\begin{proposition}[From GHC and Nilpotence to Balancing]\label{prop:ghc-nilp}
Let $X$ be a connected smooth projective complex manifold of dimension $n$ with $H^0(X, \Omega_X^q) = 0$ for all $q > w$ ($0 \le w < n$). Assume:
\begin{enumerate}
    \item $\mathrm{GHC}(X, i, 1)$ holds for all $i > w$, yielding a morphism $f : \widetilde{Z}_1 \to X$ from a smooth projective $(n-1)$-fold (possibly disconnected) with proper image $Z_1 \subsetneq X$ such that $f_* : H^{i-2}(\widetilde{Z}_1, \mathbb{Q})(-1) \twoheadrightarrow H^i(X, \mathbb{Q})$ for all $i > w$;
    \item the classical Hodge Conjecture holds on $\widetilde{Z}_1 \times X$ in codimension $n - 1$ and on $X \times Z_2$ in codimension $w$, where $g : Z_2 \hookrightarrow X$ is a smooth complete intersection of dimension $w$;
    \item the Nilpotence Conjecture~\ref{conj:nilp} holds for $X$.
\end{enumerate}
Then $X$ is balanced of weight $\le w$.
\end{proposition}
\begin{proof}
Note first that a smooth complete intersection $g : Z_2 \hookrightarrow X$ of dimension $w$ always exists unconditionally: choose an ample line bundle $\mathcal{O}_X(1)$ on $X$ and intersect $n - w$ general members of $|\mathcal{O}_X(m)|$ for $m \gg 0$ (Bertini's theorem guarantees smoothness, and connectedness holds whenever $w \ge 1$).

Write the K\"unneth decomposition $[\Delta_X] = \sum_{j=0}^{2n} \pi_j$ in $H^{2n}(X \times X, \mathbb{Q})$, with K\"unneth projectors $\pi_j \in H^{2n-j}(X, \mathbb{Q}) \otimes H^j(X, \mathbb{Q})$.
\begin{itemize}
    \item For $j \ge 2n - w$, the Weak Lefschetz theorem and Poincar\'e duality give a surjection $g_* : H^{j - 2(n-w)}(Z_2, \mathbb{Q})(-(n-w)) \twoheadrightarrow H^j(X, \mathbb{Q})$. By semisimplicity of polarizable $\mathbb{Q}$-Hodge structures, $\pi_j$ lifts to a Hodge class of type $(w, w)$ in $H^{2w}(X \times Z_2, \mathbb{Q})$, which by~(2) is represented by a cycle $\Gamma'_{2, j} \in \mathrm{CH}^w(X \times Z_2)_{\mathbb{Q}}$. Setting $\Gamma'_2 := \sum_{j \ge 2n-w} \Gamma'_{2, j}$ and $\Gamma_2 := (\mathrm{id}_X \times g)_*(\Gamma'_2) \in \mathrm{CH}^n(X \times X)_{\mathbb{Q}}$, we have $[\Gamma_2] = \sum_{j \ge 2n-w} \pi_j$.
    \item For $j < 2n - w$, put $i = 2n - j > w$ (note that if $w = 0$ and $i = 1$, then $H^1(X, \mathbb{Q}) = 0$ and $\pi_{2n-1} = 0$). By~(1), $f_* : H^{i-2}(\widetilde{Z}_1, \mathbb{Q})(-1) \twoheadrightarrow H^i(X, \mathbb{Q})$ is surjective. By semisimplicity, $\pi_j$ lifts to a Hodge class of type $(n-1, n-1)$ in $H^{2n-2}(\widetilde{Z}_1 \times X, \mathbb{Q})$, which by~(2) is represented by a cycle $\Gamma'_{1, j} \in \mathrm{CH}^{n-1}(\widetilde{Z}_1 \times X)_{\mathbb{Q}}$. Setting $\Gamma'_1 := \sum_{j < 2n-w} \Gamma'_{1, j}$ and $\Gamma_1 := (f \times \mathrm{id}_X)_*(\Gamma'_1) \in \mathrm{CH}^n(X \times X)_{\mathbb{Q}}$, we have $[\Gamma_1] = \sum_{j < 2n-w} \pi_j$.
\end{itemize}
Thus $E := \Delta_X - A$ is homologically trivial in $\mathrm{CH}^n(X \times X)_{\mathbb{Q}}$, where $A := \Gamma_1 + \Gamma_2$. By~(3), $E^m = 0$ in $\mathrm{CH}^n(X \times X)_{\mathbb{Q}}$ for some $m \ge 1$, so
\[
\Delta_X = \Delta_X - (\Delta_X - A)^m = A \circ P(A), \qquad P(A) := \sum_{k=1}^m \binom{m}{k}(-1)^{k-1} A^{k-1}.
\]
Let $K = \mathbb{C}(X)$ and act on the class of the tautological $K$-point $[\eta_X ] \in \mathrm{CH}_0(X_K)_{\mathbb{Q}}$. Setting $z' := P(A)_*([\eta_X]) \in \mathrm{CH}_0(X_K)_{\mathbb{Q}}$, \cite[Proposition~16.1.1 and~16.1.2]{Ful98} yield
\[
[\eta_X] = (\Gamma_1)_*(z') + (\Gamma_2)_*(z') = (\Gamma'_1)_*(f^*(z')) + g_*\bigl((\Gamma'_2)_*(z')\bigr) \quad \text{in } \mathrm{CH}_0(X_K)_{\mathbb{Q}}.
\]
Since $\dim(\widetilde{Z}_1)_K = n - 1$, we have $f^*(z') \in \mathrm{CH}^n((\widetilde{Z}_1)_K)_{\mathbb{Q}} = 0$, leaving $[\eta_X ] \in g_*(\mathrm{CH}_0((Z_2)_K)_{\mathbb{Q}})$. Using $\mathrm{CH}_0(X_K)_{\mathbb{Q}} = \varinjlim_{\emptyset \ne U \subset X} \mathrm{CH}_n(U \times X)_{\mathbb{Q}}$ and clearing denominators and torsion, the localization exact sequence yields $N\Delta_X = \Gamma''_1 + \Gamma''_2$ in $\mathrm{CH}_n(X \times X)$ for some $N > 0$, with $\Gamma''_2$ supported on $X \times Z_2$ ($\dim Z_2 = w$) and $\Gamma''_1$ supported on $(X \setminus U) \times X$. Hence $X$ is balanced of weight $\le w$.
\end{proof}

Returning to dimension three, the presence of odd cohomology creates an immediate structural obstruction to lifting the external-product relation~\eqref{eq:surface-rel} directly to threefolds:
\begin{proposition}[K\"unneth obstruction to external-product relations]
Let $X$ be a smooth projective complex threefold with $b_3(X) > 0$ (or $b_1(X) > 0$). Then no relation of the form
\[
0 = c\Delta_X + \Gamma_{\mathrm{ext}} \quad \text{in } \mathrm{CH}^3(X \times X)_{\mathbb{Q}}
\]
can hold with $c \ne 0$ and $\Gamma_{\mathrm{ext}} \in \sum_{a+b=3} \mathrm{CH}^a(X)_{\mathbb{Q}} \otimes \mathrm{CH}^b(X)_{\mathbb{Q}}$.
\end{proposition}
\begin{proof}
The cycle class of any external product in $\sum_{a+b=3} \mathrm{CH}^a(X)_{\mathbb{Q}} \otimes \mathrm{CH}^b(X)_{\mathbb{Q}}$ lies in
\[
\bigoplus_{a+b=3} H^{2a}(X, \mathbb{Q}) \otimes H^{2b}(X, \mathbb{Q}),
\]
whose projection to the odd K\"unneth summands $H^3(X, \mathbb{Q}) \otimes H^3(X, \mathbb{Q})$ and $H^1(X, \mathbb{Q}) \otimes H^5(X, \mathbb{Q})$ is zero. By contrast, $[\Delta_X]$ projects to the identity element in each K\"unneth summand $H^i(X, \mathbb{Q}) \otimes H^{6-i}(X, \mathbb{Q}) \cong \mathrm{End}(H^i(X, \mathbb{Q}))$, which is nonzero whenever $b_i(X) > 0$.
\end{proof}

Since $H^{1,0} = H^{2,0} = H^{3,0} = 0$ permits arbitrarily large $H^{2,1}(X) \oplus H^{1,2}(X)$ (e.g., smooth cubic or quartic threefolds), any proof of Conjecture~\ref{conj:num} in dimension $3$ cannot rely on an external-product decomposition of $\Delta_X$; it must produce a genuinely non-external correspondence $\Gamma_2$ supported on $X \times Z_2$ ($\dim Z_2 = 2$) realizing the coniveau-$1$ decomposition of $H^3(X, \mathbb{Q})$.

\section{Applying the Method to a General Pencil or Fibration of Surfaces}

On a smooth threefold $X$, direct virtual localization on the determinant-fixed Quot scheme parametrizing short exact sequences $0 \to S' \to L_1 \oplus L_2 \to Q \to 0$ with $Q$ of rank~$0$ (as in~\cite[Section~3]{OAI26}) fails: for a length-$1$ quotient $Q = \mathcal{O}_p$ at a closed point $p \in X$ (so $S' = L_1 \oplus L_2 I_p$ for the ideal sheaf $I_p$ of $p$), Serre duality gives $\mathrm{Ext}^2(I_p, \mathcal{O}_p) \cong \mathrm{Ext}^1(\mathcal{O}_p, I_p(K_X))^\vee \cong \mathbb{C} \ne 0$, so the derived Quot tangent complex $R\mathrm{Hom}(S', Q)$ has Tor-amplitude $[0,2]$ and carries no $2$-term Behrend--Fantechi perfect obstruction theory. Consequently, the most natural way to bring~\cite{OAI26} to bear on $X$ is to run the surface construction in a $1$-parameter family of surfaces $S_t \subset X$.

\subsection{Setup for Pencils and Fibrations}

Let $X$ be a smooth projective complex threefold. A pencil of surfaces $\{S_t\}_{t \in \mathbb{P}^1}$ on $X$ has a base locus $B \subset X$ of codimension $\ge 2$. Resolving the indeterminacy of the rational map $X \dashrightarrow \mathbb{P}^1$ by a sequence of blowups yields a smooth projective threefold $\tilde{X}$ birational to $X$ together with a flat morphism
\[
\pi : \tilde{X} \longrightarrow \mathbb{P}^1
\]
whose general fiber $S_t = \pi^{-1}(t)$ is a smooth projective surface. More generally, one may consider a surjective morphism $p : X \to C$ onto a smooth projective curve $C$ with connected fibers. By Theorem~\ref{thm:birat-weight}, $X$ is balanced of weight $\le w$ if and only if $\tilde{X}$ is.

\subsection{Obstructions for General Pencils ($p_g(S_t) \ge 1$)}

When a threefold $X$ with $H^{3,0}(X) = 0$ is sliced by a general hyperplane pencil (e.g., a Lefschetz pencil), adjunction gives $K_{S_t} = (K_X + H)|_{S_t}$, which typically has $p_g(S_t) > 0$. Applying the Quot-scheme virtual localization of~\cite{OAI26} to the relative family $\pi : \tilde{X} \to \mathbb{P}^1$ encounters two distinct obstructions depending on $p_g(S_t)$:

\begin{enumerate}
    \item \textit{Fiberwise obstruction vanishing for $p_g(S_t) > 0$, $q(S_t) = 0$:} On a smooth fiber $S_t$ with $q(S_t) = 0$ and $p_g(S_t) > 0$, even when the determinant obstruction map $d\det^o$ is surjective (so that the determinant-fixed Quot scheme carries a $2$-term perfect obstruction theory, as in~\cite[Lemma~3.3]{OAI26}), each of the two rank-$1$ factors contributes $+[H^2(S_t, \mathcal{O}_{S_t})]$ to the fixed obstruction bundle on $|T| \times |H|$ whenever $H^2(T) = H^2(H) = 0$, while taking the fiber over $R\Gamma(\mathcal{I}_o)[1]$ cancels only one copy. This leaves a residual trivial obstruction summand $H^2(S_t, \mathcal{O}_{S_t})$ of rank $p_g(S_t)$, whose Euler class annihilates the fixed virtual classes and prevents the positivity argument of~\cite[Section~6]{OAI26}.
    \item \textit{The borderline case $p_g(S_t) = 1$ with $H^{3,0}(\tilde{X}) = 0$:} Consider a fibration $\pi : \tilde{X} \to \mathbb{P}^1$ whose general fiber $S_t$ has $p_g(S_t) = 1$ (for example, a K3 fibration or a fibration by $p_g = 1$ general-type surfaces with $K_{S_t}^2 = 9$). By Koll\'ar's torsion-freeness theorem~\cite{Kol86}, $R^i\pi_* \omega_{\tilde{X}}$ is torsion-free---hence locally free on $\mathbb{P}^1$---for every $i \ge 0$. 
  Grothendieck duality gives an injection of the torsion sheaf $\mathcal{E}xt^1_{\mathbb{P}^1}(R^2\pi_* \mathcal{O}_{\tilde{X}}, \mathcal{O}_{\mathbb{P}^1}) \hookrightarrow R^1\pi_* \omega_{\tilde{X}/\mathbb{P}^1}$; hence $\mathcal{E}xt^1_{\mathbb{P}^1}(R^2\pi_* \mathcal{O}_{\tilde{X}}, \mathcal{O}_{\mathbb{P}^1}) = 0$ and $R^2\pi_* \mathcal{O}_{\tilde{X}}$ is locally free. Since $R^3\pi_* \mathcal{O}_{\tilde{X}} = 0$, duality then yields $R^2\pi_* \mathcal{O}_{\tilde{X}} \cong (\pi_* \omega_{\tilde{X}/\mathbb{P}^1})^\vee \cong \mathcal{O}_{\mathbb{P}^1}(-d)$ globally on $\mathbb{P}^1$, with $d \ge 0$ by semipositivity and $0 = H^{3,0}(\tilde{X}) = H^0(\mathbb{P}^1, \mathcal{O}_{\mathbb{P}^1}(d - 2))$ forcing $d \in \{0, 1\}$. When $d = 1$, $R^2\pi_* \mathcal{O}_{\tilde{X}} \cong \mathcal{O}_{\mathbb{P}^1}(-1)$ has nonzero first Chern class $-[\mathrm{pt}] \in \mathrm{CH}^1(\mathbb{P}^1)$. One might hope that this nontrivial base twist prevents the vanishing of the diagonal coefficient in the relative Quot scheme $\mathcal{B} \to \mathbb{P}^1$ (with $D = 3K_{\tilde{X}/\mathbb{P}^1}$ as in~\cite[Section~7]{OAI26}). However:
    \begin{itemize}
        \item The relative diagonal $\Delta_{\tilde{X}/\mathbb{P}^1} \subset \tilde{X} \times_{\mathbb{P}^1} \tilde{X}$ pushes forward to $\Delta_{\tilde{X}} \in \mathrm{CH}^3(\tilde{X} \times \tilde{X})$.
        \item Restricting the relative virtual localization formula to the generic fiber $S_\eta$ recovers the single-surface calculation of~\cite[Lemma~7.2]{OAI26}, where the canonical cosection gives virtual multiplicity $-s$ ($s > 0$) and the total diagonal coefficient cancels identically: $c_{\mathrm{out}} - s c_{\mathrm{mid}} = 0$.
        \item Any extra contribution arising from $c_1(R^2\pi_* \mathcal{O}_{\tilde{X}}) = -[\mathrm{pt}]$ is supported over a single point $t_0 \in \mathbb{P}^1$, hence on $S_{t_0} \times S_{t_0} \subset S_{t_0} \times \tilde{X}$. Because such a $3$-cycle is supported on $S_{t_0} \times \tilde{X}$ for a proper divisor $S_{t_0} \subsetneq \tilde{X}$ (and restricts to zero on $(\tilde{X} \setminus S_{t_0}) \times (\tilde{X} \setminus S_{t_0})$), it can be absorbed directly into the balance-pan term $\Gamma_1$ and cannot alter the coefficient of $\Delta_{\tilde{X}}$ in a balancing relation.
    \end{itemize}
\end{enumerate}

Thus, the Quot-scheme localization method of~\cite{OAI26} cannot overcome $p_g(S_t) \ge 1$ on the fibers of a pencil.

\section{Good Pencils, Kodaira Dimension $\le 0$, and the Open Frontier}

We now show that when the general fiber of a pencil or fibration has $p_g(S_t) = 0$, the surface theorem of~\cite{OAI26} combines cleanly with the relative balancing formalism of~\cite{BV96} and a relative Albanese reduction to prove Conjecture~\ref{conj:num} in full for the total space $X$---including cases with $b_3(X) > 0$.

\begin{definition}[Good pencil and good fibration]
A surjective morphism $p : X \to C$ from a smooth projective complex threefold $X$ to a smooth projective curve $C$ with connected fibers is called a \emph{good fibration} if its general fiber $S_t = p^{-1}(t)$ satisfies $p_g(S_t) = 0$. A pencil of surfaces on $X$ is called a \emph{good pencil} if, after resolving its base locus, the induced morphism $\pi : \tilde{X} \to \mathbb{P}^1$ is a good fibration.
\end{definition}

Note that if $p : X \to C$ is a good fibration, then $H^0(X, \Omega_X^3) = 0$: over the nonempty Zariski open locus $U \subset C$ where $p$ is smooth, the relative cotangent sequence gives $\Omega_{X_U}^3 \cong p^*\Omega_U^1 \otimes \Omega_{X_U/U}^2$, so the restriction of any $\omega \in H^0(X, \Omega_X^3)$ to every smooth fiber $S_t$ ($t \in U$) lies in $H^0(S_t, \Omega_{S_t}^2) \otimes \Omega_{C,t}^1 = 0$ (as $p_g(S_t) = 0$); hence $\omega$ vanishes identically on the dense open set $X_U = p^{-1}(U)$, and therefore $\omega = 0$.

\begin{theorem}[Numerical criterion for good pencils and fibrations]\label{thm:good-pencil}
Let $p : X \to C$ be a good fibration of a smooth projective complex threefold over a smooth projective curve $C$, with general fiber $S_t$.
\begin{enumerate}
    \item If $p_g(S_t) = q(S_t) = 0$ and $C \cong \mathbb{P}^1$ (a good pencil with regular fibers), then $X$ is balanced of weight $0$.
    \item If $p_g(S_t) = q(S_t) = 0$ and $g(C) > 0$, then $X$ is balanced of exact minimal weight $1$.
    \item If $p_g(S_t) = 0$ and $q(S_t) > 0$, then the relative Albanese reduction yields a smooth projective surface $\Sigma \to C$ and a smooth projective birational model $\tilde{X}$ of $X$ with a surjective morphism $\Phi : \tilde{X} \to \Sigma$ over $C$ inducing an isomorphism $\Phi_* : \mathrm{CH}_0(\tilde{X}_\Omega)_{\mathbb{Q}} \xrightarrow{\sim} \mathrm{CH}_0(\Sigma_\Omega)_{\mathbb{Q}}$ over any universal domain $\Omega \supset \mathbb{C}$. Consequently, $X$ is balanced of weight $\le w$ if and only if $H^0(X, \Omega_X^q) = 0$ for all $q > w$.
\end{enumerate}
In particular, every smooth projective complex threefold admitting a good pencil or good fibration satisfies Conjecture~\ref{conj:num} for all $w \in \{0, 1, 2\}$, and $H^3(X, \mathbb{Q})$ has coniveau $\ge 1$.
\end{theorem}

\begin{proof}
Let $K = \mathbb{C}(C)$ be the function field of $C$, let $\overline{K}$ be an algebraic closure of $K$, and let $S_{\overline{K}} = X \times_C \mathrm{Spec}\,\overline{K}$ be the geometric generic fiber. Since $\overline{K}$ is algebraically closed of characteristic $0$ and $\mathrm{tr.deg}_{\mathbb{Q}}(\overline{K}) = \mathrm{tr.deg}_{\mathbb{Q}}(\mathbb{C}) = 2^{\aleph_0}$, there is an abstract field isomorphism $\overline{K} \cong \mathbb{C}$. Applying~\cite[Theorem~1.1, Corollary~1.2]{OAI26} (and~\cite{BKL76} when $\kappa(S_{\overline{K}}) < 2$) to the smooth projective surface $S_{\overline{K}}$ yields a balancing over $\overline{K}$:
\[
N \Delta_{S_{\overline{K}}} = \Gamma_{1, \overline{K}} + \Gamma_{2, \overline{K}} \quad \text{in } \mathrm{CH}_2(S_{\overline{K}} \times_{\overline{K}} S_{\overline{K}}),
\]
with $N > 0$ and balance pans $Z_{1, \overline{K}}, Z_{2, \overline{K}} \subset S_{\overline{K}}$ satisfying $\dim Z_{1, \overline{K}} = 0$ when $q(S_t) = 0$, and $\dim Z_{1, \overline{K}} \le 1$ when $q(S_t) > 0$.

\medskip
\noindent\textit{Step 1: Spreading out to a relative balancing.}
The cycles $\Gamma_{1, \overline{K}}, \Gamma_{2, \overline{K}}$, their supports $Z_{1, \overline{K}}, Z_{2, \overline{K}}$, and the finite collection of rational functions witnessing the rational equivalence above are all defined over a finite field extension $K'/K$. Let $\varphi : C' \to C$ be the corresponding finite morphism of smooth projective curves, and shrink to a nonempty Zariski open $U' \subset C'$ over which $p' : X'_{U'} = X \times_C U' \to U'$ is smooth and projective, and the closures $Z'_1, Z'_2 \subset X'_{U'}$ of $Z_{1, K'}, Z_{2, K'}$ are flat over $U'$. Taking the closures $\Gamma'_1, \Gamma'_2$ in $X'_{U'} \times_{U'} X'_{U'}$ gives
\[
N \Delta_{X'_{U'}/U'} = \Gamma'_1 + \Gamma'_2 \quad \text{in } \mathrm{CH}_3(X'_{U'} \times_{U'} X'_{U'}),
\]
so $p' : X'_{U'} \to U'$ is a balanced morphism in the sense of~\cite[Definition~1.8]{BV96}.

\medskip
\noindent\textit{Step 2: Case (2) via relative balancing and one-sided localization.}
Let $X'$ be a smooth projective resolution of singularities of the main component of $(X \times_C C')_{\mathrm{red}}$ (the Zariski closure of $X'_{U'}$ in $X \times_C C'$), chosen to be an isomorphism over the smooth open locus $X'_{U'}$. Then $X'$ is irreducible, $X'_{U'}$ is dense in $X'$, and $X'$ admits a proper surjective morphism $\Phi_0 : X' \to X$ of degree $\deg(\varphi)$ and a morphism $p' : X' \to C'$ with $(p')^{-1}(U') = X'_{U'}$ and $\dim(X' \setminus X'_{U'}) \le 2$.

Observe that $X'_{U'} \times_{U'} X'_{U'} = X' \times_{C'} X'_{U'}$ is a \emph{closed} subscheme of $X' \times_{\mathbb{C}} X'_{U'}$ (it is the preimage of $\Delta_{C'} \subset C' \times C'$ under $p' \times p'|_{X'_{U'}}$: if $p'(x_1) = p'(x_2) \in U'$, then $x_1 \in (p')^{-1}(U') = X'_{U'}$). Pushing forward the relative balancing along the closed immersion $j : X'_{U'} \times_{U'} X'_{U'} \hookrightarrow X' \times X'_{U'}$ gives
\[
N \Delta_{X'}|_{X' \times X'_{U'}} = j_*(\Gamma'_1) + j_*(\Gamma'_2) \quad \text{in } \mathrm{CH}_3(X' \times X'_{U'}).
\]
Let $\overline{\Gamma'_1}$ and $\overline{\Gamma'_2}$ be the closures of $j_*(\Gamma'_1)$ and $j_*(\Gamma'_2)$ in $\overline{Z'_1} \times X'$ and $X' \times \overline{Z'_2}$, respectively. Then $N\Delta_{X'} - \overline{\Gamma'_1} - \overline{\Gamma'_2}$ restricts to $0$ on $X' \times X'_{U'}$, whose complement in $X' \times X'$ is $X' \times (X' \setminus X'_{U'})$. By the localization exact sequence for Chow groups,
\[
N \Delta_{X'} = \overline{\Gamma'_1} + (\overline{\Gamma'_2} + \zeta) \quad \text{in } \mathrm{CH}_3(X' \times X'),
\]
where $\zeta$ is supported on $X' \times (X' \setminus X'_{U'})$. Thus $X'$ is balanced with first pan $\overline{Z'_1}$ of dimension $\dim Z_{1, K'} + 1 = 1$ in Case~(2) and proper second pan $\overline{Z'_2} \cup (X' \setminus X'_{U'})$. Applying~\cite[Proposition~1.3]{BV96} to the proper surjective morphism $\Phi_0 : X' \to X$ shows that $X$ is balanced of weight $\le 1$ in Case~(2). Since $p^* H^0(C, \Omega_C^1) \ne 0$ implies $H^0(X, \Omega_X^1) \ne 0$, \eqref{eq:nec} rules out weight $0$ and the minimal weight is exactly $1$.

\medskip
\noindent\textit{Step 3: Weight $0$ in Case (1) ($C \cong \mathbb{P}^1$ and $q(S_t) = 0$).}
Choose an irreducible curve $M \subset X$ dominating $\mathbb{P}^1$ (for example, the intersection of $X$ with two general hyperplanes), and let $d = \deg(M \to \mathbb{P}^1) > 0$. Fix a universal domain $\Omega \supset \mathbb{C}$ of countable transcendence degree over $\mathbb{C}$ (so $|\Omega| = 2^{\aleph_0} = |\mathbb{C}|$ and $\Omega \cong \mathbb{C}$ abstractly), and let $U \subset \mathbb{P}^1$ be the nonempty Zariski open locus of smooth fibers.
For every $t \in U(\Omega)$, applying~\cite[Theorem~1.1]{OAI26} (and~\cite{BKL76} when $\kappa(S_t) < 2$) to the fiber $S_t := (X_\Omega)_t$ over $\Omega \cong \mathbb{C}$ yields $\mathrm{CH}_0(S_t)^0_{\mathbb{Q}} = 0$. Therefore, for every point $x \in S_t(\Omega)$,
\[
d[x] = [M_{\Omega, t}] \quad \text{in } \mathrm{CH}_0(S_t)_{\mathbb{Q}} \longrightarrow \mathrm{CH}_0(X_\Omega)_{\mathbb{Q}},
\]
where $M_{\Omega, t}$ is the fiber of $M_\Omega \to \mathbb{P}^1_\Omega$ over $t$. Since $M_\Omega \to \mathbb{P}^1_\Omega$ is flat of degree $d$ over the rational curve $\mathbb{P}^1_\Omega$, all classes $[M_{\Omega, t}]$ are rationally equivalent to a fixed $0$-cycle $[M_{\Omega, t_0}]$ in $\mathrm{CH}_0(X_\Omega)$. By the moving lemma for $0$-cycles on the smooth projective threefold $X_\Omega$, every $0$-cycle on $X_\Omega$ is rationally equivalent to one supported in the dense open union $p^{-1}(U)_\Omega$ of smooth fibers. Hence $\mathrm{CH}_0(X_\Omega)^0_{\mathbb{Q}} = 0$. Fixing a $\mathbb{C}$-point $x_0 \in X(\mathbb{C})$, we obtain $\mathrm{CH}_0((X \setminus \{x_0\})_\Omega)_{\mathbb{Q}} = 0$, hence $\mathrm{CH}_0((X \setminus \{x_0\})_{\mathbb{C}(X)})_{\mathbb{Q}} = 0$ (since the kernel under field extension is torsion), and~\cite[Proposition~1]{BS83} directly yields a balancing of $X$ over $\mathbb{C}$ of weight $0$.

\medskip
\noindent\textit{Step 4: Relative Albanese reduction in Case (3) ($p_g(S_t) = 0$ and $q(S_t) > 0$).}
Consider the canonical $K$-morphism $S_K \to \mathrm{Alb}^1_{S_K/K}$ over $K = \mathbb{C}(C)$ and take its Stein factorization $\alpha_K : S_K \to B_K$ directly over $K$. Since Stein factorization commutes with the flat base change $K \subset \overline{K}$ and $\mathrm{char}\,K = 0$, $\alpha_{\overline{K}} : S_{\overline{K}} \to B_{\overline{K}}$ is the Stein factorization of the Albanese morphism of $S_{\overline{K}}$. Because $p_g(S_{\overline{K}}) = 0$ and $q(S_{\overline{K}}) = q > 0$, the image $B_{\overline{K}}$ cannot have dimension $2$ (otherwise the wedge of two pulled-back $1$-forms would give a nonzero holomorphic $2$-form on $S_{\overline{K}}$). Thus $B_K$ is a smooth projective curve over $K$. Moreover, $\alpha_{\overline{K}}^* : H^0(B_{\overline{K}}, \Omega^1) \hookrightarrow H^0(S_{\overline{K}}, \Omega^1)$ is injective, so $g(B_{\overline{K}}) \le q$, while the universal property of $\mathrm{Alb}^0$ yields a morphism $\mathrm{Alb}^0(S_{\overline{K}}) \to J(B_{\overline{K}})$ splitting the surjective map $J(B_{\overline{K}}) \to \mathrm{Alb}^0(S_{\overline{K}})$; hence $g(B_{\overline{K}}) = q$ and $J(B_{\overline{K}}) \xrightarrow{\sim} \mathrm{Alb}^0(S_{\overline{K}})$ is an isomorphism. Spreading out $\alpha_K$ over $C$ and resolving indeterminacy produces a smooth projective surface $\Sigma \to C$ (with general fiber $B_t$), a smooth projective birational model $\tilde{X}$ of $X$, and a surjective morphism $\Phi : \tilde{X} \to \Sigma$ over $C$.

Choose a nonempty Zariski open $U_C \subset C$ over which $\tilde{X}_{U_C} \to U_C$ and $\Sigma_{U_C} \to U_C$ are smooth projective and the relative Albanese morphism $\mathrm{Alb}^0(\tilde{X}_{U_C}/U_C) \to \mathrm{Alb}^0(\Sigma_{U_C}/U_C) \cong \mathrm{Pic}^0_{\Sigma_{U_C}/U_C}$ is an isomorphism
(valid on a dense open since it is an isomorphism at the generic point of $C$), and let $U_0 \subset \Sigma_{U_C}$ be a dense Zariski open over which $\Phi$ is smooth. Fix a general hyperplane section $M \subset \tilde{X}$ so that $\Phi|_M : M \to \Sigma$ is finite flat of degree $d > 0$ over a dense open $U_\Sigma \subset U_0$.

Fix a universal domain $\Omega \supset \mathbb{C}$ of countable transcendence degree over $\mathbb{C}$ (so $\Omega \cong \mathbb{C}$). For every $t \in U_C(\Omega)$, the surface $S_t = \tilde{X}_t$ has $p_g(S_t) = 0$ and $q(S_t) > 0$, hence $\kappa(S_t) < 2$; by~\cite{BKL76}, $(\Phi_t)_* : \mathrm{CH}_0(S_t)^0 \xrightarrow{\sim} \mathrm{Alb}^0(S_t)(\Omega) \cong \mathrm{CH}_0(B_t)^0$ is an isomorphism. For any $x \in \Phi^{-1}(U_\Sigma)(\Omega)$ with $y = \Phi(x) \in U_\Sigma(\Omega)$ and $F_y = \Phi^{-1}(y) \subset S_t$, the degree-zero $0$-cycle $d[x] - [M_\Omega \cdot F_y]$ on $S_t$ pushes forward to $d[y] - d[y] = 0$ in $\mathrm{CH}_0(B_t)^0$, so $d[x] = [M_\Omega \cdot F_y]$ in $\mathrm{CH}_0(\tilde{X}_\Omega)$. Moving $0$-cycles into $\Phi^{-1}(U_\Sigma)(\Omega)$ and $U_\Sigma(\Omega)$ shows that
\[
\Phi_* : \mathrm{CH}_0(\tilde{X}_\Omega)_{\mathbb{Q}} \xrightarrow{\;\sim\;} \mathrm{CH}_0(\Sigma_\Omega)_{\mathbb{Q}}
\]
is an isomorphism, with inverse $\frac{1}{d}(\Gamma_M)_*$, where $\iota_M : M \hookrightarrow \tilde{X}$ is the inclusion and $\Gamma_M = ((\Phi|_M) \times \iota_M)_*[M] \in \mathrm{CH}_2(\Sigma \times \tilde{X})$. Since $\Phi_*$ and $\frac{1}{d}(\Gamma_M)_*$ are induced by correspondences defined over $\mathbb{C}$, and any $0$-cycle over an arbitrary universal domain $\Omega' \supset \mathbb{C}$ is defined over a finitely generated extension of $\mathbb{C}$ inside $\Omega'$ (which embeds into $\Omega$ over $\mathbb{C}$), the same $\mathrm{CH}_0(-)_{\mathbb{Q}}$-isomorphism holds over every universal domain $\Omega' \supset \mathbb{C}$.

Now suppose $H^0(X, \Omega_X^q) = 0$ for all $q > w$. Since $\Phi$ is surjective, $\Phi^* : H^0(\Sigma, \Omega_\Sigma^q) \hookrightarrow H^0(\tilde{X}, \Omega_{\tilde{X}}^q) \cong H^0(X, \Omega_X^q)$ is injective, so $H^0(\Sigma, \Omega_\Sigma^q) = 0$ for all $q > w$:
\begin{itemize}
    \item If $w = 0$, then $p_g(\Sigma) = q(\Sigma) = 0$, so~\cite{BKL76} and~\cite[Theorem~1.1]{OAI26} give $\mathrm{CH}_0(\Sigma_\Omega)^0_{\mathbb{Q}} = 0$, hence $\mathrm{CH}_0(\tilde{X}_\Omega)^0_{\mathbb{Q}} = 0$. As in Step~3, \cite[Proposition~1]{BS83} and Theorem~\ref{thm:birat-weight} imply that $X$ is balanced of weight $0$.
    \item If $w = 1$, then $p_g(\Sigma) = 0$. If $q(\Sigma) = 0$, the case $w = 0$ above already yields weight $0 \le 1$. If $q(\Sigma) > 0$, then $\kappa(\Sigma) < 2$ and~\cite{BKL76} gives representability of $\mathrm{CH}_0(\Sigma_\Omega)^0$. Let $S_{\ge 2} \subset \Sigma$ denote the finite set of points whose fibers under $\Phi$ have dimension $2$ (finite since $\dim \tilde{X} = 3$). Choose a general smooth hyperplane section $D \subset \Sigma$ avoiding $S_{\ge 2}$ and meeting $U_\Sigma$ densely (so $J(D) \to \mathrm{Alb}(\Sigma)$ is surjective by Lefschetz, and hence $\mathrm{CH}_0(D_\Omega) \to \mathrm{CH}_0(\Sigma_\Omega)$ is surjective), and set $D' := M \cap \Phi^{-1}(D)$. Over $D \cap U_\Sigma$, $\Phi|_M$ is finite, so $M \cap \Phi^{-1}(D \cap U_\Sigma)$ has dimension $1$; over the finite set $D \setminus U_\Sigma \subset \Sigma \setminus S_{\ge 2}$, every fiber $\Phi^{-1}(y)$ has dimension $1$, so $M \cap \Phi^{-1}(y)$ has dimension $\le 1$. Hence $\dim D' = 1$. Moving $0$-cycles on $D_\Omega$ into $(D \cap U_\Sigma)(\Omega)$ shows that $\mathrm{CH}_0(\tilde{X}_\Omega)_{\mathbb{Q}} = \frac{1}{d}(\Gamma_M)_*(\mathrm{CH}_0(\Sigma_\Omega)_{\mathbb{Q}})$ is supported on $D'_\Omega$. Since $D'$ is defined over $\mathbb{C}$, $\mathrm{CH}_0((\tilde{X} \setminus D')_{\mathbb{C}(\tilde{X})})_{\mathbb{Q}} = 0$, so~\cite[Proposition~1]{BS83} and Theorem~\ref{thm:birat-weight} imply that $X$ is balanced of weight $\le 1$ (and exact minimal weight $1$ when $H^{1,0}(X) \ne 0$).
    \item If $w = 2$, moving $0$-cycles on $\Sigma_\Omega$ into $U_\Sigma(\Omega)$ shows that $\mathrm{CH}_0(\tilde{X}_\Omega)_{\mathbb{Q}} = \frac{1}{d}(\Gamma_M)_*(\mathrm{CH}_0(\Sigma_\Omega)_{\mathbb{Q}})$ is supported on the surface $M_\Omega$ defined over $\mathbb{C}$. By~\cite[Proposition~1]{BS83} and Theorem~\ref{thm:birat-weight}, $X$ is balanced of weight $\le 2$ (and exact minimal weight $2$ when $H^{2,0}(X) \ne 0$).
\end{itemize}

\medskip
\noindent\textit{Coniveau consequence.}
In all three cases, $X$ is balanced (hence universally balanced) of weight $\le 2$, so~\cite[Corollary~2.8]{BV96} implies that $H^3(X, \mathbb{Q})$ has coniveau $\ge 1$.
\end{proof}

\begin{corollary}[Uniruled threefolds]\label{cor:uniruled}
Let $X$ be a smooth projective complex threefold with Kodaira dimension $\kappa(X) = -\infty$. Then Conjecture~\ref{conj:num} holds for $X$ and for every $w \in \{0, 1, 2\}$.
\end{corollary}

\begin{proof}
By the three-dimensional Minimal Model Program~\cite{Mor88}, $X$ is birational to a Mori fiber space $\phi : X' \to B$, where $X'$ is a projective threefold with $\mathbb{Q}$-factorial terminal singularities, $\phi$ has connected fibers with $-K_{X'}$ $\phi$-ample, and $\dim B \in \{0, 1, 2\}$.
\begin{itemize}
    \item \textit{Case $\dim B = 0$:} $X'$ is a $\mathbb{Q}$-Fano threefold with terminal singularities, hence rationally connected~\cite{Zha06, HM07}. Thus $X$ is rationally connected, so $\mathrm{CH}_0(X_\Omega)^0 = 0$ and $H^0(X, \Omega_X^q) = 0$ for all $q > 0$, giving weight $0$ via~\cite[Proposition~1]{BS83}.
    \item \textit{Case $\dim B = 1$:} $B$ is a smooth projective curve and the general fiber of $\phi$ is a smooth del Pezzo surface ($p_g = q = 0$). Resolving singularities of $X'$ gives a good fibration over $B$, and Theorem~\ref{thm:good-pencil}(1)--(2) (without invoking~\cite{OAI26}, since del Pezzo surfaces are rational) together with Theorem~\ref{thm:birat-weight} settle Conjecture~\ref{conj:num} for $X$.
    \item \textit{Case $\dim B = 2$:} Resolving singularities of $B$ and the indeterminacy of $X \dashrightarrow B$ yields a smooth projective birational model $\tilde{X}$ of $X$, a smooth projective surface $\Sigma$ birational to $B$, and a surjective morphism $\Phi : \tilde{X} \to \Sigma$ whose general fiber is isomorphic to $\mathbb{P}^1$. Let $U_0 \subset \Sigma$ be a dense Zariski open over which $\Phi$ is a smooth $\mathbb{P}^1$-bundle, and let $M \subset \tilde{X}$ be a general hyperplane section such that $\Phi|_M : M \to \Sigma$ is finite flat of degree $d > 0$ over a dense open $U_\Sigma \subset U_0$. Over any universal domain $\Omega \supset \mathbb{C}$, every fiber $F_y \cong \mathbb{P}^1_\Omega$ ($y \in U_\Sigma(\Omega)$) satisfies $\mathrm{CH}_0(F_y)^0 = 0$, so $d[x] = [M_\Omega \cdot F_y]$ in $\mathrm{CH}_0(\tilde{X}_\Omega)$ for every $x \in \Phi^{-1}(U_\Sigma)(\Omega)$. Hence $\Phi_* : \mathrm{CH}_0(\tilde{X}_\Omega)_{\mathbb{Q}} \xrightarrow{\sim} \mathrm{CH}_0(\Sigma_\Omega)_{\mathbb{Q}}$ is an isomorphism with inverse $\frac{1}{d}(\Gamma_M)_*$ (where $\Gamma_M = ((\Phi|_M) \times \iota_M)_*[M]$ as in Step~4 of Theorem~\ref{thm:good-pencil}), and the exact argument at the end of Step~4 of Theorem~\ref{thm:good-pencil} proves Conjecture~\ref{conj:num} for $X$ in all cases $w \in \{0, 1, 2\}$ (genuinely invoking~\cite{OAI26} when $w = 0$ and $\Sigma$ is a general-type surface with $p_g = q = 0$).
\end{itemize}
\end{proof}
\begin{proposition}[Threefolds with a smooth minimal model of Kodaira dimension~$0$]\label{prop:kappa0}
Let $X$ be a smooth projective complex threefold birational to a smooth projective minimal model $X_0$ with $\kappa(X_0) = 0$ (i.e., $K_{X_0}$ is nef and $\kappa(X_0) = 0$). Then Conjecture~\ref{conj:num} holds for $X$ and for every $w \in \{0, 1, 2\}$.
\end{proposition}

\begin{proof}
By Theorem~\ref{thm:birat-weight} and the birational invariance of $H^0(-, \Omega^q)$, we may replace $X$ by $X_0$ and assume that $K_X$ is nef. By the abundance theorem for minimal threefolds~\cite{Kaw92}, $mK_X \sim 0$ for some $m \ge 1$, so $c_1(X) = 0 \in H^2(X, \mathbb{Q})$. By the Beauville--Bogomolov decomposition theorem~\cite{Bea83} (passing to the Galois closure of the finite \'etale cover, which remains of the same type since strict Calabi--Yau threefolds and K3 surfaces are simply connected and finite \'etale covers of abelian varieties are abelian varieties), $X$ admits a finite \'etale Galois cover $\tilde{X} \to X$ with finite Galois group $G$ acting freely on $\tilde{X}$, where $\tilde{X}$ is either a strict Calabi--Yau threefold $Y$, a product $S \times E$ of a K3 surface and an elliptic curve, or an abelian threefold $A$. In all three cases $\chi(\mathcal{O}_{\tilde{X}}) = 0$, hence $\chi(\mathcal{O}_X) = \frac{1}{|G|}\chi(\mathcal{O}_{\tilde{X}}) = 0$.

If $H^{3,0}(X) \ne 0$, then~\eqref{eq:nec} excludes balancing of weight $\le 2$ and Conjecture~\ref{conj:num} holds. Assume henceforth that $H^{3,0}(X) = 0$. Then $0 = \chi(\mathcal{O}_X) = 1 - h^{1,0}(X) + h^{2,0}(X)$ gives $h^{1,0}(X) = 1 + h^{2,0}(X) \ge 1$, which rules out $\tilde{X} = Y$ (since $h^{1,0}(X) \le h^{1,0}(Y) = 0$) and leaves two cases:
\begin{itemize}
    \item \textit{Case 1 ($\tilde{X} = S \times E$):} Since $h^{1,0}(X) \le h^{1,0}(S \times E) = 1$, we have $(h^{1,0}(X), h^{2,0}(X), h^{3,0}(X)) = (1, 0, 0)$. For every $g \in G$, the map $\mathrm{pr}_E \circ g : S \times \{e\} \to E$ is constant because $h^{1,0}(S) = 0$, so $g$ induces an automorphism $g_E$ of $E$ and restricts to isomorphisms $S \times \{e\} \xrightarrow{\sim} S \times \{g_E(e)\}$. Because $H^0(S, T_S) = 0$, $\mathrm{Aut}(S)$ is discrete, so the resulting morphism $E \to \mathrm{Aut}(S)$ is constant and $G$ acts diagonally as $g(s, e) = (g_S(s), g_E(e))$. Set $A_1 := E$, $F := S$, and $\tilde{G} := G$. Since $h^{1,0}(X) = 1$, every $g_E$ acts trivially on $H^{1,0}(E)$ and is therefore a torsion translation $e \mapsto e + c_g$ with $c_g \in E[|G|]$; moreover, $H^{2,0}(S)^{\tilde{G}} = H^{2,0}(S \times E)^G = H^{2,0}(X) = 0$ and $H^{1,0}(S) = 0$.
    \item \textit{Case 2 ($\tilde{X} = A$):} Write each $g \in G$ as $g(x) = \rho(g)(x) + t_g$ with $\rho(g) \in \mathrm{Aut}_{\mathrm{gp}}(A)$ and $t_g \in A$. Since $H^{3,0}(A)^G = H^{3,0}(X) = 0$, $\rho$ is nontrivial, so $h^{1,0}(X) = \dim H^{1,0}(A)^G \le 2$; thus $(h^{1,0}(X), h^{2,0}(X), h^{3,0}(X))$ is either $(1, 0, 0)$ or $(2, 1, 0)$. Set $P := \sum_{g \in G} \rho(g) \in \mathrm{End}(A)$, $A_1 := \mathrm{im}(P)$, and $F := (\ker P)^0$. Then $A_1$ and $F$ are abelian subvarieties with $\dim A_1 = \dim(T_0 A)^G = h^{1,0}(X) \in \{1, 2\}$ and $\dim F = 3 - h^{1,0}(X)$, and the addition map $\mu : A_1 \times F \to A$ is a finite \'etale isogeny with finite kernel $K = \{(z, -z) : z \in A_1 \cap F\}$. Since $\rho(g)|_{A_1} = \mathrm{id}_{A_1}$ and $\rho(g)(F) = F$ for every $g \in G$, the group $\tilde{G}$ of all automorphisms of $A_1 \times F$ lifting elements of $G$ along $\mu$ fits into a short exact sequence $1 \to K \to \tilde{G} \to G \to 1$, acts freely on $A_1 \times F$ with $(A_1 \times F)/\tilde{G} \cong X$, and has the diagonal form $\tilde{g}(a_1, y) = (a_1 + c_{\tilde{g}}, \tilde{g}_F(y))$ with $c_{\tilde{g}} \in A_1[|\tilde{G}|]$. Because $\mu^*$ identifies $H^{p,0}(A)^G$ with $H^{p,0}(A_1 \times F)^{\tilde{G}}$ and $\tilde{G}$ acts trivially on $H^{1,0}(A_1)$, comparing dimensions gives $H^{1,0}(F)^{\tilde{G}} = 0$, and when $\dim F = 2$ (so $\dim A_1 = 1$), $H^{1,0}(A_1) \otimes H^{2,0}(F)^{\tilde{G}} = H^{3,0}(A_1 \times F)^{\tilde{G}} = H^{3,0}(X) = 0$ forces $H^{2,0}(F)^{\tilde{G}} = 0$.
\end{itemize}

In both cases, we obtain a finite \'etale Galois quotient $q : A_1 \times F \to X = (A_1 \times F)/\tilde{G}$ of degree $N := |\tilde{G}|$, where $A_1$ is an abelian variety of dimension $h^{1,0}(X) \in \{1, 2\}$, $F$ is a smooth connected projective variety with $\kappa(F) = 0$, $\tilde{G}$ acts diagonally with torsion translations $c_{\tilde{g}} \in A_1[N]$ on $A_1$, and $H^{p,0}(F)^{\tilde{G}} = 0$ for all $p > 0$.

\smallskip
\noindent\emph{Step 1: Torsion translations on $A_1$.}
For any $c \in A_1[N]$, let $x := [c] - [0]$ in the Pontryagin ring $\mathrm{CH}_0(A_1)$ over $\mathbb{C}$. By Bloch's nilpotence theorem~\cite[Theorem~0.1]{Blo76}, $x^{*(\dim A_1 + 1)} = 0$; since $\dim A_1 \le 2$, we have $x^{*3} = 0$. Expanding
\[
0 = [Nc] - [0] = ([0] + x)^{*N} - [0] = N x + \binom{N}{2} x^{*2}
\]
and taking the Pontryagin product with $x$ yields $N x^{*2} = 0$, whence $N^2 x = 0$ in $\mathrm{CH}_0(A_1)$. Thus $[c] = [0]$ in $\mathrm{CH}_0(A_1)_{\mathbb{Q}}$. For any universal domain $\Omega \supset \mathbb{C}$ and any $a_1 \in A_1(\Omega)$, translating by $a_1$ gives $[a_1 + c] = [a_1]$ in $\mathrm{CH}_0(A_{1,\Omega})_{\mathbb{Q}}$.

\smallskip
\noindent\emph{Step 2: $\tilde{G}$-orbits on $F$.}
Let $\bar{G}_F := \mathrm{im}(\tilde{G} \to \mathrm{Aut}(F))$ of order $r \mid N$, and let $U_1 \subset F/\bar{G}_F$ be a nonempty Zariski open over which the quotient map $\pi_F : F \to F/\bar{G}_F$ is finite \'etale of degree $r$, with preimage $V_F := \pi_F^{-1}(U_1)$. Choose a smooth projective resolution $\Sigma \to F/\bar{G}_F$ that is an isomorphism over $U_1$, and resolve the indeterminacy of $F \dashrightarrow \Sigma$ by a birational morphism $\psi : \tilde{F} \to F$ (isomorphic over $V_F$) yielding a surjective generically finite morphism $\phi : \tilde{F} \to \Sigma$ of degree $r$ with $\phi^{-1}(U_1) = \psi^{-1}(V_F) \cong V_F$. Pullback of holomorphic and pluricanonical forms gives injections $H^{p,0}(\Sigma) \hookrightarrow H^{p,0}(F)^{\tilde{G}} = 0$ for all $p > 0$ and $H^0(\Sigma, \omega_\Sigma^{\otimes m}) \hookrightarrow H^0(F, \omega_F^{\otimes m})$ for all $m \ge 1$, so $\kappa(\Sigma) \le \kappa(F) = 0$. Hence $\mathrm{CH}_0(\Sigma_\Omega)^0 = 0$, by~\cite{BKL76} if $\dim \Sigma = 2$ and because $\Sigma \cong \mathbb{P}^1$ if $\dim \Sigma = 1$. Fix $y_0 \in V_F(\mathbb{C})$ with image $\bar{y}_0 \in U_1(\mathbb{C})$. Since $\phi$ is finite \'etale over $U_1$, applying the pullback $\phi^* : \mathrm{CH}_0(\Sigma_\Omega) \to \mathrm{CH}_0(\tilde{F}_\Omega)$ (\cite[Section~8.1]{Ful98}) and $\psi_*$ to $[\bar{y}] = [\bar{y}_0]$ gives $\sum_{h \in \bar{G}_F} [h(y)] = \sum_{h \in \bar{G}_F} [h(y_0)]$ in $\mathrm{CH}_0(F_\Omega)$ for every $y \in V_F(\Omega)$. Multiplying by $N/r$ yields
\[
\sum_{\tilde{g} \in \tilde{G}} [\tilde{g}_F(y)] = \sum_{\tilde{g} \in \tilde{G}} [\tilde{g}_F(y_0)] =: z_0 \quad \text{in } \mathrm{CH}_0(F_\Omega).
\]

\smallskip
\noindent\emph{Step 3: Conclusion.}
The image $U := q(A_1 \times V_F) \subset X$ is a dense Zariski open, and $Z := q(A_1 \times \mathrm{supp}(z_0)) \subset X$ is a closed $\mathbb{C}$-subvariety of dimension $\dim A_1 = h^{1,0}(X)$. For every $x = q(a_1, y) \in U(\Omega)$, Steps~1 and~2 give
\[
N[x] = q_*\!\left(\sum_{\tilde{g} \in \tilde{G}} [a_1 + c_{\tilde{g}}] \times [\tilde{g}_F(y)]\right) = q_*\!\left([a_1] \times \sum_{\tilde{g} \in \tilde{G}} [\tilde{g}_F(y)]\right) = q_*([a_1] \times z_0)
\]
in $\mathrm{CH}_0(X_\Omega)_{\mathbb{Q}}$, which is supported on $Z_\Omega$. By the moving lemma for $0$-cycles on $X_\Omega$, we obtain $\mathrm{CH}_0((X \setminus Z)_\Omega)_{\mathbb{Q}} = 0$, hence $\mathrm{CH}_0((X \setminus Z)_{\mathbb{C}(X)})_{\mathbb{Q}} = 0$ since $Z$ is defined over $\mathbb{C}$. By~\cite[Proposition~1]{BS83}, $X$ is balanced over $\mathbb{C}$ of weight $\le h^{1,0}(X)$. When $(h^{1,0}, h^{2,0}, h^{3,0}) = (1, 0, 0)$, this gives exact minimal weight $1$ (by~\eqref{eq:nec}); when $(h^{1,0}, h^{2,0}, h^{3,0}) = (2, 1, 0)$, this gives exact minimal weight $2$ (by~\eqref{eq:nec}). Thus Conjecture~\ref{conj:num} holds for $X$ for every $w \in \{0, 1, 2\}$.
\end{proof}

\begin{remark}
Theorem~\ref{thm:good-pencil}(1) illustrates how relative balancing circumvents the K\"unneth obstruction of Section~1: a threefold $X \to \mathbb{P}^1$ fibered by general-type surfaces with $p_g = q = 0$ can have arbitrarily large $b_3(X)$ (arising from the monodromy of $H^2(S_t, \mathbb{Q})$ around singular fibers), yet it is balanced of weight $0$. The pan $Z_1$ is a single point, while the non-external correspondence $\Gamma_2$ supported on $X \times Z_2$ (with $\dim Z_2 = 2$) automatically carries the $H^3(X) \otimes H^3(X)$ K\"unneth component of $N\Delta_X$.

Moreover, in Theorem~\ref{thm:good-pencil}(3), whenever $q(S_t) = 1$ (for example, for any fibration by bielliptic surfaces or properly elliptic surfaces with $p_g = 0, q = 1$), the fibers $B_t$ of $\Sigma \to C$ have genus $1$, so $\Sigma$ is an elliptic surface ($\kappa(\Sigma) \le 1$). In this case Conjecture~\ref{conj:num} holds for $X$ using only~\cite{BKL76}, without invoking~\cite{OAI26}. By contrast, when $q(S_t) \ge 2$, the general fiber $S_t$ is ruled and $\Phi : \tilde{X} \to \Sigma$ is a conic bundle whose base $\Sigma$ can be a surface of general type with $p_g(\Sigma) = q(\Sigma) = 0$, where~\cite{OAI26} is genuinely needed for $w = 0$.
\end{remark}

\begin{remark}[Limitations of virtual localization and the open frontier for $\kappa(X) \ge 0$]\label{rem:frontier}
Beyond good fibrations, uniruled threefolds, and smooth minimal models with $\kappa(X) = 0$, even refined variants of the virtual-localization strategy of~\cite{OAI26} hit four independent obstructions on smooth projective threefolds with $\kappa(X) \ge 0$ and $H^{3,0}(X) = 0$:
\begin{enumerate}
    \item \emph{Failure of derived $K$-theoretic localization on $\mathfrak{Quot}_X(L_1 \oplus L_2)$:} Attempting to bypass $2$-term obstruction theories via the derived structure sheaf $[\mathcal{O}_{\mathfrak{B}}] \in G_0^{\mathbb{G}_m}(B)$ fails already for the derived Quot scheme $\mathfrak{U}_1 = \mathfrak{Quot}^1_{\mathbb{A}^3}(\mathcal{O}_{\mathbb{A}^3})$ of length-$1$ quotients on $\mathbb{A}^3$. Since $\mathrm{Ext}^2(I_p, \mathcal{O}_p) \cong \mathbb{C}$, the minimal cdga model of $\mathcal{O}_{\mathfrak{U}_1}$ has an even homological degree-$2$ generator $w$ ($dw = 0$), giving $\mathcal{O}_{\mathfrak{U}_1} \simeq \mathbb{C}[x_1, x_2, x_3] \otimes \Lambda(u_1, u_2, u_3) \otimes \mathbb{C}[w]$; hence $\pi_{2k}(\mathcal{O}_{\mathfrak{U}_1}) \ne 0$ for all $k \ge 0$ and $[\mathcal{O}_{\mathfrak{B}}]$ does not exist in $G_0(B)$.
    \item \emph{Local Calabi--Yau $4$-fold localization on $Y = \mathrm{Tot}(K_X)$:} Embedding $X$ as the zero section of $Y = \mathrm{Tot}(K_X)$ breaks Oh--Thomas equivariant localization because the fiber-scaling $\mathbb{G}_m$-action scales the holomorphic $4$-form $\Omega_Y$ nontrivially, while nonzero Higgs fields in $\mathrm{Hom}_X(E, E(K_X))$ destroy properness of the ambient moduli space and prevent a global polynomial pushforward $\Xi(t) \in \mathrm{CH}^*(X \times X)[t]$.
        \item \emph{Quasi-smooth rank-$2$ master spaces:} Although $\mathrm{Hilb}(X, \beta, n)$ carries a canonical $2$-term obstruction theory on every smooth threefold, adding a $\mathbb{G}_m$-action via a rank-$2$ master space with split fixed sheaves $E = E_1 \oplus E_2$ ($E_i = L_i\mathcal{I}_{W_i}$, $A = L_1 - L_2$) requires $\mathrm{Ext}^3(E, E)_0^\vee \cong \mathrm{Hom}(E, E(K_X))_0 = 0$. Whenever $K_X$ is nef and nonzero ($\kappa(X) \ge 1$), the identity $H^2 \cdot (A + K_X) + H^2 \cdot (-A + K_X) = 2H^2 \cdot K_X > 0$ forces at least one of $A + K_X$ or $-A + K_X$ to have strictly positive degree against $H^2$, obstructing the simultaneous vanishing of $\mathrm{Hom}(E, E(K_X))_0$ across the relevant fixed components. A notable near-miss occurs for $\kappa(X) = 0$ orbifolds $\mathcal{X} = [Y/\tau]$ (the quotient of a strict Calabi--Yau threefold $Y$ by an anti-symplectic involution $\tau$ with isolated fixed points), where $K_{\mathcal{X}}$ is nontrivial $2$-torsion and a quasi-smooth rank-$2$ master space can be constructed on the Deligne--Mumford stack $\mathcal{X}$.
    \item \emph{The covering-curve / GHC catch-22:} Even if a quasi-smooth equivariant moduli space produces a Chow relation $0 = c\Delta_X + \Gamma_{\mathrm{curves}} + \Gamma_{\mathrm{ext}}$ with $c \ne 0$ on a threefold with $b_3(X) > 0$, the nonzero $H^3(X, \mathbb{Q}) \otimes H^3(X, \mathbb{Q})$ K\"unneth component of $-c[\Delta_X]$ must be cancelled by fixed components $\mathcal{M}_\beta$ parametrizing $1$-dimensional subschemes $C \subset X$. Whenever $\mathcal{M}_\beta$ is a covering family of curves on $X$, the resulting incidence correspondence dominates $X \times X$ and is not balanced; confining it to a proper divisor $Z_2 \subsetneq X$ already presupposes the Generalized Hodge Conjecture for $H^3(X, \mathbb{Q})$.
\end{enumerate}

Table~\ref{tab:frontier} summarizes the resulting boundary for Conjecture~\ref{conj:num} in dimension three 
(after~\cite{OAI26}). Note that for $\kappa(X) \ge 0$, Miyaoka's pseudo-effectivity of $c_2$ gives $\chi(\mathcal{O}_{X_{\min}}) = -\frac{1}{24} K_{X_{\min}} \cdot c_2 \le 0$ on any smooth minimal model, forcing $h^{1,0} + h^{3,0} \ge 1 + h^{2,0} \ge 1$; hence weight-$0$ threefolds of non-negative Kodaira dimension can only arise from minimal models with nonempty terminal singularities. The sharpest open test case is the resolution $X = \widetilde{Y/\tau}$ of a strict Calabi--Yau quotient by an anti-symplectic involution with isolated fixed points ($\kappa(X) = 0$, $H^{1,0} = H^{2,0} = H^{3,0} = 0$, $b_3(X) > 0$).

\begin{table}[htbp]
\centering
\small
\begin{tabular}{@{}p{2.0cm}p{5.8cm}p{7.0cm}@{}}
\toprule
\textbf{Kodaira dim.} & \textbf{Settled} & \textbf{True open frontier ($H^{3,0}(X) = 0$)} \\
\midrule
$\kappa = -\infty$ & All uniruled threefolds, for all $w \in \{0, 1, 2\}$ (Corollary~\ref{cor:uniruled}). & None. \\[4pt]
$\kappa = 0$ & All threefolds admitting a smooth minimal model (via Proposition~\ref{prop:kappa0}), as well as Kummer threefolds~\cite[Example~3.4]{BV96}. & Terminal minimal models with nonempty singular locus, e.g., $X = \widetilde{Y/\tau}$ for an anti-symplectic CY3 involution with isolated fixed points ($H^{q,0}=0$ for $q > 0$, $b_3 > 0$). \\[4pt]
$\kappa = 1$ & Iitaka fibrations $X \to C$ with Enriques or bielliptic fibers (via Theorem~\ref{thm:good-pencil}). & Iitaka fibrations by K3 or abelian surfaces ($p_g(S_t) = 1$) with $H^{3,0}(X) = 0$. \\[4pt]
$\kappa = 2$ & Good pencils/fibrations and products. & Elliptic threefolds $X \to \Sigma$ (e.g., with multiple fibers or general-type base $\Sigma$) and $H^{3,0}(X) = 0$. \\[4pt]
$\kappa = 3$ & Good pencils/fibrations (in particular, products). & General-type threefolds with $H^{3,0}(X) = 0$ (terminal minimal models in the weight-$0$ case). \\
\bottomrule
\end{tabular}
\caption{Status of Conjecture~\ref{conj:num} for smooth projective complex threefolds across Kodaira dimensions.}\label{tab:frontier}
\end{table}
\end{remark}
\clearpage 
\appendix
\section{Errata Corrige to \emph{Balanced Varieties}}

We take this opportunity to correct several errors and imprecisions in our earlier note~\cite{BV96}.

\subsection{Proof of Proposition~1.2 and Counterexample to Weight Preservation on Open Subsets}

\begin{itemize}
    \item \textit{Error in the proof of~\cite[Proposition~1.2]{BV96}:} For a dense Zariski open subset $U \subset X$ with complement $Z = X \setminus U$, the proof in~\cite{BV96} asserts that a cycle on $X \times X$ restricting to $0$ on $U \times U$ is supported on $Z \times Z$. This is incorrect: the complement of $U \times U$ in $X \times X$ is $(Z \times X) \cup (X \times Z)$, not $Z \times Z$.
    \item \textit{Corrected proof of~\cite[Proposition~1.2]{BV96} (without weight):} Let $\Gamma_1, \Gamma_2$ be closures in $X \times X$ of the cycles $\Gamma_1^U, \Gamma_2^U$ supported on $(Z_1 \cap U) \times U$ and $U \times (Z_2 \cap U)$. Since $N\Delta_X - \Gamma_1 - \Gamma_2$ restricts to $0$ in $\mathrm{CH}_n(U \times U)$, the localization exact sequence gives
    \[
    N\Delta_X - \Gamma_1 - \Gamma_2 = \eta_1 + \eta_2 \quad \text{in } \mathrm{CH}_n(X \times X),
    \]
    where $\eta_1$ is supported on $Z \times X$ and $\eta_2$ is supported on $X \times Z$. Since $U$ is dense, $\dim Z < n$, so $Z_1 \cup Z$ and $Z_2 \cup Z$ are proper closed subschemes of $X$, and $N\Delta_X = (\Gamma_1 + \eta_1) + (\Gamma_2 + \eta_2)$ is a balancing of $X$.
    \item \textit{Failure of weight preservation on open subsets:} The correction above enlarges both pans by $Z$, so weight is \emph{not} preserved under passing from an open subset $U$ to $X$ (nor under arbitrary dominant rational maps between non-proper varieties), as the following counterexample shows.
\end{itemize}

\begin{example}[Counterexample to weight preservation for open subsets]\label{ex:open-counterexample}
Let $E$ be a smooth complex elliptic curve, let $X = E \times \mathbb{P}^1$, and let $U = E \times \mathbb{A}^1 \subset X$ with complement $Z = E \times \{\infty\}$. Since $H^0(X, \Omega_X^1) \cong H^0(E, \Omega_E^1) \ne 0$, \cite[Proposition~2.4]{BV96} implies that $X$ is \emph{not} balanced of weight $0$ (its minimal weight is $1$). However, in $U \times U = E \times E \times \mathbb{A}^1 \times \mathbb{A}^1$ with coordinates $(e_1, e_2, t_1, t_2)$, the diagonal $\Delta_U = \Delta_E \times \Delta_{\mathbb{A}^1}$ is the divisor of the global regular function $t_1 - t_2$ on $\Delta_E \times \mathbb{A}^2$. Hence $\Delta_U = 0$ in $\mathrm{CH}_2(U \times U)$, so $U$ is balanced of weight $0$ (in fact $ -\infty$, with empty pans). In $X \times X$, the poles of $t_1 - t_2$ lie on $(Z \times X) \cup (X \times Z)$, forcing the pan dimension to jump from $0$ to $\dim Z = 1$.
\end{example}

\subsection{Birational Invariance of Weight for Smooth Projective Varieties}

In~\cite[Lemma~1.7]{BV96}, for a proper birational morphism $f : X' \to X$ between smooth varieties with $f : X' \setminus Z' \xrightarrow{\sim} X \setminus Z$, the pullback formula $N\Delta_{X'} = (f \times f)^*(\Gamma_1) + (f \times f)^*(\Gamma_2) - N\zeta_f$ yields pans $f^{-1}(Z_1)$ and $f^{-1}(Z_2) \cup Z'$. If $Z_1$ meets the center $Z$, $\dim f^{-1}(Z_1)$ may exceed $\dim Z_1$. Nevertheless, weight $\le w$ is preserved under proper birational morphisms over arbitrary fields, and under dominant rational maps between smooth projective varieties whenever indeterminacy admits a smooth projective resolution:

\begin{theorem}[Birational invariance of weight]\label{thm:birat-weight}
Let $k$ be a field and let $n \ge 1$.
\begin{enumerate}
    \item Let $g : \widetilde{X} \to X'$ be a proper birational morphism between irreducible smooth projective varieties of dimension $n$ over $k$. Then $X'$ is balanced of weight $\le w$ if and only if $\widetilde{X}$ is balanced of weight $\le w$.
    \item Assume that $\mathrm{char}\,k = 0$---or, more generally, that $k$ is a perfect field in a dimension $n$ where resolution of singularities holds (in particular, for $n \le 3$), or simply that the indeterminacy of $f$ admits a smooth projective resolution over $k$. If $f : X' \dashrightarrow X$ is a dominant rational map between irreducible smooth projective varieties of dimension $n$ over $k$ and $X'$ is balanced of weight $\le w$, then $X$ is balanced of weight $\le w$. In particular, being balanced of weight $\le w$ is a birational invariant of smooth projective varieties.
\end{enumerate}
\end{theorem}

\begin{proof}
We first prove~(1). The backward implication follows directly from~\cite[Proposition~1.3]{BV96}, since $g$ is proper and surjective. For the forward implication, let $N\Delta_{X'} = \Gamma_1 + \Gamma_2$ in $\mathrm{CH}_n(X' \times_k X')$ be a balancing of $X'$ with $N > 0$ and pans $Z_1, Z_2 \subsetneq X'$. Transposing the factors of $X' \times_k X'$ if necessary, we may assume $\dim Z_1 \le w$. Let $K = k(X') = k(\widetilde{X})$, and restrict the balancing to the generic fiber $X'_K$ of the second projection. Since $Z_2 \subsetneq X'$ does not contain the generic point $\eta_{X'}$, $\Gamma_2$ restricts to $0$, giving
\[
N[\eta_{X'}] = (\iota_K)_*[\gamma_1] \quad \text{in } \mathrm{CH}_0(X'_K),
\]
where $\iota : Z_1 \hookrightarrow X'$ is the inclusion and $\gamma_1 = \sum_{j=1}^m c_j [z_j] \in Z_0((Z_1)_K)$.

For each irreducible component $Z_1^{(i)}$ of $Z_1$ with generic point $\xi_i$, the fiber $g^{-1}(\xi_i)$ is nonempty and of finite type over $\kappa(\xi_i)$, so it contains a closed point $y_i$ with $[\kappa(y_i) : \kappa(\xi_i)] < \infty$. Setting $\widetilde{Z}_1^{(i)} := \overline{\{y_i\}} \subset g^{-1}(Z_1^{(i)})$ (with reduced structure) and $\widetilde{Z}_1 := \bigcup_i \widetilde{Z}_1^{(i)}$, we have $\dim \widetilde{Z}_1 = \dim Z_1 \le w$, and the restriction $h := g|_{\widetilde{Z}_1} : \widetilde{Z}_1 \to Z_1$ is proper, surjective, and generically finite onto each irreducible component of $Z_1$.

After base change to $K$, $h_K : (\widetilde{Z}_1)_K \to (Z_1)_K$ remains proper and surjective. For each closed point $z_j$ in the support of $\gamma_1$, choose a closed point $\tilde{z}_j \in h_K^{-1}(z_j)$, so that $(h_K)_*([\tilde{z}_j]) = e_j [z_j]$ with $e_j = [\kappa(\tilde{z}_j) : \kappa(z_j)] < \infty$. Setting $M := \mathrm{lcm}(e_1, \dots, e_m) \ge 1$ and $\tilde{\gamma}_1 := \sum_{j=1}^m c_j (M/e_j) [\tilde{z}_j] \in Z_0((\widetilde{Z}_1)_K)$, we obtain $(h_K)_*(\tilde{\gamma}_1) = M\gamma_1$. Letting $\tilde{\iota} : \widetilde{Z}_1 \hookrightarrow \widetilde{X}$ be the inclusion, we have $(g_K)_*([\eta_{\widetilde{X}}]) = [\eta_{X'}]$ and hence
\[
(g_K)_*\!\bigl(MN[\eta_{\widetilde{X}}] - (\tilde{\iota}_K)_*[\tilde{\gamma}_1]\bigr) = MN[\eta_{X'}] - M(\iota_K)_*[\gamma_1] = 0 \quad \text{in } \mathrm{CH}_0(X'_K).
\]
By~\cite[Example~16.1.11]{Ful98} (valid over any field $K$; in characteristic~$0$, this also follows directly from~\cite[Lemma~1.7]{BV96} by resolving the support of $\zeta_{g_K}$), the pushforward $(g_K)_* : \mathrm{CH}_0(\widetilde{X}_K) \xrightarrow{\sim} \mathrm{CH}_0(X'_K)$ is an isomorphism. Therefore
\[
MN[\eta_{\widetilde{X}}] = (\tilde{\iota}_K)_*[\tilde{\gamma}_1] \quad \text{in } \mathrm{CH}_0(\widetilde{X}_K) = \varinjlim_{\emptyset \ne U \subset \widetilde{X}} \mathrm{CH}_n(\widetilde{X} \times_k U).
\]
Choosing a closure $\widetilde{\Gamma}_1$ of $\tilde{\gamma}_1$ supported on $\widetilde{Z}_1 \times_k \widetilde{X}$, there is a nonempty Zariski open $U \subset \widetilde{X}$ such that $MN\Delta_{\widetilde{X}} - \widetilde{\Gamma}_1$ restricts to $0$ in $\mathrm{CH}_n(\widetilde{X} \times_k U)$. Since the complement of $\widetilde{X} \times_k U$ in $\widetilde{X} \times_k \widetilde{X}$ is $\widetilde{X} \times_k \widetilde{Z}_2$ with $\widetilde{Z}_2 := \widetilde{X} \setminus U \subsetneq \widetilde{X}$, the localization exact sequence gives
\[
MN\Delta_{\widetilde{X}} = \widetilde{\Gamma}_1 + \widetilde{\Gamma}_2 \quad \text{in } \mathrm{CH}_n(\widetilde{X} \times_k \widetilde{X}),
\]
where $\widetilde{\Gamma}_2$ is supported on $\widetilde{X} \times_k \widetilde{Z}_2$. Since $\dim \widetilde{Z}_1 \le w$, $\widetilde{X}$ is balanced of weight $\le w$.

Part~(2) follows immediately, noting that the characteristic-$0$ (or perfect-field resolution) hypothesis is used solely to resolve the indeterminacy of $f$: resolution of singularities yields an irreducible smooth projective variety $\widetilde{X}$ equipped with a proper birational morphism $g : \widetilde{X} \to X'$ and a proper surjective morphism $\widetilde{f} : \widetilde{X} \to X$. By~(1), $\widetilde{X}$ is balanced of weight $\le w$, and by~\cite[Proposition~1.3]{BV96}, so is $X$.
\end{proof}

\subsection{Minor Corrections and Typos in~\cite{BV96}}

\begin{enumerate}
     \item \textit{Definition~1.1:} The balance pans $Z_1, Z_2 \subset X$ should be required to be nowhere dense ($\dim Z_i < n$) when $X$ is reducible, and the weight $\min\{\dim Z_1, \dim Z_2\} \in \{-\infty\} \cup \{0, 1, \dots, n-1\}$ is a \emph{non-negative} integer whenever $X$ is proper of dimension $n \ge 1$ (not a positive integer, as weight $0$ occurs for $\mathbb{P}^n$ and surfaces with $p_g = q = 0$, while non-proper varieties can have empty pans and weight $-\infty$ as in Example~\ref{ex:open-counterexample}).
    \item \textit{Proposition~1.3:} To ensure that $f_*[X] = \deg(f)[X']$ with a single integer $\deg(f)$, one should assume $X$ and $X'$ are irreducible (or that $f$ has constant degree on all irreducible components).
    \item \textit{Definition~1.8:} The relative balancing equation should include a positive integer multiple $N$: $N\Delta_{X/S} = \Gamma_1 + \Gamma_2$ in $\mathrm{CH}_{n+i}(X \times_S X)$.
    \item \textit{Corollary~2.3 and subsequent remark:} In the remark immediately following Corollary~2.3 (whose assumption of Kato's conjecture for function fields is now unconditional by Rost--Voevodsky), the assertion for weight $\le 1$ should read ``\emph{rational} and Abel--Jacobi equivalence coincide in codimension~$2$'' (i.e., the Abel--Jacobi map $\mathrm{CH}^2(X)_{\mathrm{hom}} \to J^2(X)$ is injective), rather than ``homological and Abel--Jacobi equivalence coincide'' (which fails whenever $J^2(X) \ne 0$, e.g., for a smooth cubic threefold or a surface with $p_g = 0$ and $q > 0$).
    \item \textit{Section~1 (generic fiber limit formula):} The limit identity at the end of Section~1 should read $\mathrm{CH}_n(X_\eta \times_{k(S)} X_\eta) \cong \varinjlim_V \mathrm{CH}_{n+i}((X \times_S X) \times_S V)$.
    \item \textit{Proposition~2.4:} The phrase ``$F^\bullet H^*$ are real vector spaces'' should read ``complex vector spaces''.
    \item \textit{Proposition~2.6:} The equivalence requires $\dim X \ge 2$ (for $\dim X = 1$, any smooth projective curve of genus $g \ge 1$ has representable $A_0(X) = J(X)$, yet is not balanced since every proper closed subscheme has dimension $0$).
    \item \textit{Proposition~2.7:} The statement holds with weight preserved: if $X$ is universally balanced of weight $\le w$ over a field $k$, then spreading out a balancing of $X_\Omega$ to an integral scheme $S$ of finite type over $k$, specializing to a closed point $s \in S$, and taking the trace along $\mathrm{Spec}\,k(s) \to \mathrm{Spec}\,k$ yields a balancing of $X$ over $k$ of weight $\le w$.
    \item \textit{Example~3.1:} For $n \ge 2$, $\mathrm{CH}_n(\mathbb{P}_k^n \times \mathbb{P}_k^n) \cong \bigoplus_{r=0}^n \mathbb{Z}[\mathbb{P}^r \times \mathbb{P}^{n-r}]$ has rank $n + 1$ (rather than $2$), so the diagonal balancing of $\mathbb{P}_k^n$ has pans $Z_1 = \{x_0\}$ (a closed point) and $Z_2 = H \cong \mathbb{P}_k^{n-1}$ (a hyperplane), still yielding weight $\min\{0, n - 1\} = 0$.
\end{enumerate}


\begin{thebibliography}{10}

\bibitem{BV96}
L.~Barbieri-Viale, \emph{Balanced varieties}, in Algebraic $K$-theory and its applications (Trieste, 1997), World Sci.\ Publ., River Edge, NJ, 1999, 298--312.

\bibitem{Bea83}
A.~Beauville, \emph{Vari\'et\'es K\"ahleriennes dont la premi\`ere classe de Chern est nulle}, J.\ Differential Geom.\ \textbf{18} (1983), 755--782.

\bibitem{Blo76}
S.~Bloch, \emph{Some elementary theorems about algebraic cycles on abelian varieties}, Invent.\ Math.\ \textbf{37} (1976), 215--228.

\bibitem{Blo80}
S.~Bloch, \emph{Lectures on Algebraic Cycles}, Duke Univ.\ Math.\ Series IV, Durham, NC, 1980; 2nd ed., Cambridge Univ.\ Press, 2010.

\bibitem{BKL76}
S.~Bloch, A.~Kas, and D.~Lieberman, \emph{Zero cycles on surfaces with $p_g = 0$}, Compositio Math.\ \textbf{33} (1976), 135--145.

\bibitem{BS83}
S.~Bloch and V.~Srinivas, \emph{Remarks on correspondences and algebraic cycles}, Amer.\ J.\ Math.\ \textbf{105} (1983), 1235--1253.

\bibitem{Ful98}
W.~Fulton, \emph{Intersection Theory}, 2nd ed., Ergebnisse der Mathematik und ihrer Grenzgebiete, 3.~Folge, vol.~2, Springer, 1998.

\bibitem{Gro69}
A.~Grothendieck, \emph{Hodge's general conjecture is false for trivial reasons}, Topology \textbf{8} (1969), 299--303.

\bibitem{HM07}
C.~D.~Hacon and J.~McKernan, \emph{On Shokurov's rational connectedness conjecture}, Duke Math.\ J.\ \textbf{138} (2007), 119--136.

\bibitem{Kaw92}
Y.~Kawamata, \emph{Abundance theorem for minimal threefolds}, Invent.\ Math.\ \textbf{108} (1992), 229--246.


\bibitem{Kol86}
J.~Koll\'ar, \emph{Higher direct images of dualizing sheaves~I}, Ann.\ of Math.\ (2) \textbf{123} (1986), 11--42.

\bibitem{Mor88}
S.~Mori, \emph{Flip theorem and the existence of minimal models for $3$-folds}, J.\ Amer.\ Math.\ Soc.\ \textbf{1} (1988), 117--253.

\bibitem{OAI26}
OpenAI, \emph{Bloch's conjecture for surfaces with $p_g = 0$}, OpenAI Math Release preprint (September 24, 2026),
                  \href{https://github.com/openai/math/blob/main/preprints/Blochs-Conjecture-for-Surfaces-with-pg-equals-q-equals-0-September-24-2026/paper.pdf}{https://github.com/openai/math}.
                  
\bibitem{Voe95}
V.~Voevodsky, \emph{A nilpotence theorem for cycles algebraically equivalent to zero}, Internat.\ Math.\ Res.\ Notices (1995), no.~4, 187--198.

\bibitem{Zha06}
Q.~Zhang, \emph{Rational connectedness of log $\mathbb{Q}$-Fano varieties}, J.\ Reine Angew.\ Math.\ \textbf{590} (2006), 131--142.

\end{thebibliography}
\end{document}